\documentclass[letterpaper]{amsart}
\usepackage[T1]{fontenc}
\usepackage{amssymb}
\usepackage{amsmath}
\usepackage{amsthm}
\usepackage[dvipsnames]{xcolor}
\usepackage[shortlabels]{enumitem}
\usepackage{braket,comment,soul,cancel}
\usepackage{hyperref}
\usepackage{pdfpages,faktor}
\usepackage{graphicx,mathabx,bbm}
\usepackage{caption}
\usepackage{subcaption}
\usepackage{mathrsfs} 
\usepackage{tikz-cd} 
\usepackage{bm}
\usepackage{enumitem}
\usepackage{mathtools}
\usepackage{pgfplots}
\usepackage{import}
\usepackage{xifthen}
\usepackage{transparent}
\usepackage{xargs} 
\usepackage{mathabx}
\usepackage{array,tabularx}
\usepackage{float}
\usepackage{adjustbox}
\newcolumntype{C}[1]{>{\centering\arraybackslash\hspace{0pt}}p{#1}}
\newcolumntype{Y}{>{\centering\arraybackslash}X}

\usepackage[colorinlistoftodos,prependcaption,textsize=tiny]{todonotes}
\newcommandx{\unsure}[2][1=]{\todo[linecolor=red,backgroundcolor=red!25,bordercolor=red,#1]{#2}}
\newcommandx{\change}[2][1=]{\todo[linecolor=blue,backgroundcolor=blue!25,bordercolor=blue,#1]{#2}}
\newcommandx{\info}[2][1=]{\todo[linecolor=OliveGreen,backgroundcolor=OliveGreen!25,bordercolor=OliveGreen,#1]{#2}}
\newcommandx{\improvement}[2][1=]{\todo[linecolor=Plum,backgroundcolor=Plum!25,bordercolor=Plum,#1]{#2}}

\makeatletter
\DeclareFontFamily{U}{tipa}{}
\DeclareFontShape{U}{tipa}{m}{n}{<->tipa10}{}
\newcommand{\arc@char}{{\usefont{U}{tipa}{m}{n}\symbol{62}}}%

\newcommand{\arc}[1]{\mathpalette\arc@arc{#1}}

\newcommand{\arc@arc}[2]{%
  \sbox0{$\m@th#1#2$}%
  \vbox{
    \hbox{\resizebox{\wd0}{\height}{\arc@char}}
    \nointerlineskip
    \box0
  }%
}
\makeatother

\definecolor{mainred}{RGB}{185,40,40}
\definecolor{extgreen}{RGB}{10,120,55}
\definecolor{intblue}{RGB}{20,75,160}
\definecolor{cardfill}{RGB}{255,250,246}
\definecolor{lightgray}{RGB}{248,248,248}

\usetikzlibrary{arrows.meta,positioning,calc}
\definecolor{myblue}{RGB}{22,52,120}
\definecolor{lightblue}{RGB}{245,248,255}
\definecolor{mygreen}{RGB}{31,94,54}
\definecolor{lightgreen}{RGB}{242,248,243}
\definecolor{mypurple}{RGB}{103,66,148}
\definecolor{lightpurple}{RGB}{248,244,252}
\definecolor{mygold}{RGB}{184,127,20}
\definecolor{lightgold}{RGB}{255,249,236}
\definecolor{myred}{RGB}{150,45,52}
\definecolor{lightred}{RGB}{253,244,245}
\definecolor{myteal}{RGB}{17,180,190}
\definecolor{lightteal}{RGB}{214,239,239}
\definecolor{mfGreen}{RGB}{232,244,232}
\definecolor{mfBlue}{RGB}{232,241,250}

\numberwithin{equation}{section}
\theoremstyle{plain}
\newtheorem{theorem}{Theorem}[section]

\newtheorem{prop}[theorem]{Proposition}
\newtheorem{lem}[theorem]{Lemma}

\newtheorem{question}[theorem]{Question}
\newtheorem*{question*}{Question}

\theoremstyle{definition}
\newtheorem{defn}[theorem]{Definition}

\theoremstyle{definition}

\newcommand{\C}{\mathbb{C}}

\newcommand{\Proj}{\mathbb{P}}
\newcommand{\Q}{\mathbb{Q}}

\newcommand{\N}{\mathbb{N}}
\newcommand{\D}{\mathbb{D}}

\newcommand{\NA}{\mathrm{NA}}

\newcommand{\disk}{disk}

\renewcommand{\epsilon}{\varepsilon}

\DeclareMathOperator{\height}{ht}

\pgfplotsset{compat=1.18} 

\numberwithin{figure}{section}

\title[Transcendence of Lyapunov exponent]{Transcendence of Lyapunov exponent for holomorphic families of rational maps}

\begin{author}[Z.~Li]{Ziang Li}
\address{Department of Mathematics, Cornell University, 212 Garden Ave, Ithaca, NY 14853, USA}
\email{zl844@cornell.edu}
\end{author}
\begin{author}[Y.~Luo]{Yusheng Luo}
\address{Department of Mathematics, Cornell University, 212 Garden Ave, Ithaca, NY 14853, USA}
\email{yusheng.s.luo@gmail.com, yl3769@cornell.edu}
\thanks{Y.L. was partially supported by NSF Grant DMS-2349929 and Simons Foundation.}
\end{author}

\begin{document}

\begin{abstract}
    In this paper, we construct a holomorphic family of quadratic rational maps $f_t: \Proj^1_\C\rightarrow \Proj^1_\C$ for which the Lyapunov exponent $L(f_t)$ with respect to the measure of maximal entropy has the property that $\lim_{t\to 0}\frac{L(f_t)}{\log |t|^{-1}}$ is a transcendental number. This answers Favre's question about its rationality.
\end{abstract}

\maketitle

\section{Introduction}
Let $f: \Proj^1_\C \rightarrow \Proj^1_\C$ be a rational map of degree $d \geq 2$, and let $\mu$ be the unique measure of maximal entropy of $f$.
The Lyapunov exponent of $f$ is defined as 
$$
L = \int_{\Proj^1_\C} \log |f'| \, d\mu.
$$

The asymptotics of the Lyapunov exponent in degenerating families of rational maps has received considerable attention in recent years \cite{DF14, BG15, DF16, DO18, Fav20,Fav25, FG26, BK26}.
It has provided new tools to understand rigidity results for the multiplier spectrum \cite{GOV20, JX23} and the degenerations of rational maps in the moduli space \cite{Luo22}.

For a meromorphic one-parameter family, the Lyapunov exponent has a well-defined logarithmic growth rate.
More precisely, let $\{f_t\}_{t\in \D^*}$ be a holomorphic family of rational maps of degree $d\ge 2$ on $\Proj^1_\C$, whose coefficients extend meromorphically across $t=0$, and write $L_t=L(f_t)$.
By \cite[Theorem~C]{Fav20}, there exists a constant $L_{\NA} \geq 0$ such that
\begin{equation}
    L_t = L_{\NA} \log |t|^{-1} + o(\log |t|^{-1}).
\end{equation}
This formula is proved for endomorphisms of $\Proj^k_\C$ in \cite{Fav20}. For rational maps on $\Proj^1_\C$, this asymptotic also follows from \cite[Theorem~1.4]{DeM03} and \cite[Proposition~3.1]{DeM16}.

Motivated by the rationality question of canonical heights in \cite{DG19}, Favre asked whether the coefficient $L_{\NA}$ is always rational \cite[Problem 1]{Fav20}.

In this paper, we give an answer to this rationality problem.
\begin{theorem}
\label{thm:main}
    There exists a holomorphic family $\{f_t\}_{t\in \D^*}$ of quadratic rational maps on $\Proj^1_\C$ whose coefficients extend to meromorphic functions on $\D$ such that
    $$
    L_{\NA} = \lim_{t \to 0} L_t/ \log |t|^{-1}
    $$
    is a transcendental number.
\end{theorem}
We believe our methods are flexible enough to produce a holomorphic family with any prescribed value of $L_{\NA}$. The family we construct here is the limit of algebraic families, and we expect it to be non-algebraic. 

This leads to the following question (cf. \cite[Question~1.6]{DG19}).
\begin{question}
    Is there an algebraic family $\{f_t\}_{t\in \D^*}$ of rational maps on $\Proj^1_\C$ such that $L_{\NA}$ is irrational?
\end{question}

\subsection*{Non-Archimedean Lyapunov exponent and local heights}
The logarithmic growth rate $L_{\NA}$ has a natural dynamical interpretation.
Expanding the coefficients of $f_t$ in Laurent series at $t=0$ gives a single rational map $f\in\C((t))(z)$.
Following \cite{Kiw14}, we view $f$ as acting on the Berkovich projective line over $K$, the completion of the field of complex Puiseux series. 
Normalize the $t$-adic valuation by $v(t)=1$, Favre's theorem \cite[Theorem~C]{Fav20} identifies the limit 
$$
L_{\NA}=\lim_{t\to 0}\frac{L_t}{\log |t|^{-1}}
$$
with the Lyapunov exponent of $f$ with respect to its non-Archimedean equilibrium measure.

The non-Archimedean Lyapunov exponent $L_{\NA}$ can be expressed via the {\em local height} at the critical points as follows.
Let $F = (P, Q)$ be a normalized homogeneous lift of $f$ as in \cite[\S 2.3]{DG19}. Given any point $x\in \Proj^1_K$, we express $x$ in homogeneous coordinates $X = (X_1, X_2) \in K^2$ so that $\min\{v(X_1), v(X_2)\} = 0$.
The {\em order} is defined as
$$
\sigma_F(x) = \min\{v(P(X)), v(Q(X))\}.
$$
Note that this is well defined, as it does not depend on our choice of representative of $X$, subject to the chosen normalization condition (see \cite[\S 3]{DG19}). Also note that it does depend on the choice of the lift $F$.
It follows from \cite[Lemma 10.1]{BR10} that $\sigma_F(\cdot)$ is uniformly bounded on $\Proj^1_\C$, so we have a well-defined limit
$$
\eta_F(x) := \frac{1}{d}\sum_{n\geq 0}\frac{\sigma_F(f^n(x))}{d^n}.
$$
We remark that the quantity $-\eta_F(x) - \min\{0, v(x)\}$ is known as the {\em local canonical height} at $x$, see \cite[Lemma 3.1]{DG19} or \cite[Theorem 5.3]{CS93}.

%Equip the field of Puiseux series with the absolute value \(|x| = e^{-v(x)}\) and let \(\|\cdot\|\) be the corresponding maximal norm.
It follows from \cite[\S 3]{DG19} and \cite[\S 2.4]{GOV20} that 
\begin{equation}
    L_\NA = -\sum_{c\in \mathrm{Crit}(f)} \eta_F(c) + q_F,
\label{eq:height}
\end{equation}
where $q_F= \sum_{c\in\operatorname{Crit}(f)}\log\|C_c^F\|_K-\log|\operatorname{Res}F|_K \in\Q$.
Here, $C_c^F$ denotes a homogeneous lift of the critical point $c$ chosen as in \cite[\S 2.4]{GOV20}, and $\operatorname{Res}F$ denotes the resultant of $F$.
Thus, by \eqref{eq:height}, the transcendence of $L_\NA$ hinges on controlling $\eta_F(c)$ for all critical points of $F$.

We remark that in \cite{DG19}, DeMarco and Ghioca proved that a rational map can have points of irrational local height. In \cite[Theorem 1.3]{DG19}, they fixed one quadratic map $f$ and proved that as one varies $x \in \Proj^1_K$, the local height of $x$ can achieve any number in $[-1, 0]$.
In their example, both critical points have rational local height.
Our strategy is motivated by their method. We carefully choose a holomorphic family so that the sum of the local heights at critical points are transcendental.

\subsection*{Previous results on the rationality of \texorpdfstring{$L_{\NA}$}{L\_NA}}
The non-Archimedean Lyapunov exponent $L_{\NA}$ is well understood in several cases.
For example, Favre and Rivera-Letelier  classified the dynamics of $f$ when $L_{\NA} = 0$ \cite[Corollary~D]{FRL25} (see also \cite[Propositions~11.4 and~11.5]{Luo22}).

Another case arises in degree two. In Milnor's parametrization $\mathcal{M}_2\simeq\C^2$ \cite{Mil93}, the loci $\operatorname{Per}_n(0)$ are algebraic curves parametrizing quadratic rational maps with a critical point of exact period $n$. At each puncture of these curves, $L_{\NA}$ is rational. Indeed, Kiwi's classification \cite{Kiw14} implies that both critical points are contained in the non-Archimedean Fatou set, so their local heights are rational \cite[Proposition~6.1]{DM23}. The rationality of $L_{\NA}$ then follows from the formula~\eqref{eq:height}. See \cite{Kiw26} for further analysis of the dynamics near the cusps of $\operatorname{Per}_n(0)$ curves using rescaling limits and Puiseux series.

In 2018, the second author constructed a rational map with formal power series coefficients whose non-Archimedean Lyapunov exponent is irrational. That construction was never made public. Here we develop the underlying idea further to obtain the desired holomorphic family.

\subsection*{Proof outline} Although our construction is motivated by the geometry of the Berkovich space, our proof uses the language of moving frames and rescaling limits in the sense of Shishikura and Kiwi \cite{Kiw15} which are briefly summarized in Section~\ref{subsec:mf}.  
We organize the frames into a finite tree of spheres and prescribe the itinerary of the marked critical point on this tree, in the spirit of kneading theory for tree maps \cite{MT88, BS08}.

We start with a two-parameter family \(f_{t,\lambda}\) of degree $2$ rational maps with critical points \(c_+=c_+(t,\lambda)\) and \(c_-=c_-(t,\lambda)\) (see Equation~\eqref{eq:f}). Here, $\lambda$ is later chosen as a holomorphic function of $t$ with $\lambda(0)\neq 0$. In particular, $v(\lambda)=0$. 
To prove the main theorem, we show that
\begin{itemize}
    \item $\eta_F(c_+)$ is transcendental; and 
    \item $\eta_F(c_-)$ is rational.
\end{itemize}

In Section~\ref{sec:rescaling}, we describe the dynamics of this family on a finite tree of spheres (see Figure~\ref{fig:moving-frames}). %This tree of spheres can be realized as a finite subtree in the Berkovich space. 
We summarize the important properties of the rescaling limits in Proposition~\ref{lem:rescalinglimit}. %The values $\eta_F(c_\pm)$ can be computed explicitly by the itinerary of the projection of critical orbits onto this finite tree.

In Section~\ref{sec:contraction}, we show that for any admissible sequence $\nu$, we can construct a holomorphic function $\lambda=\lambda_\nu(t)$ such that the itinerary of $c_+$ corresponds to the sequence $\nu$, while the itinerary of $c_-$ is always periodic and independent of $\nu$ (see Theorem~\ref{thm:order}). This is achieved in Lemmas~\ref{lem:inverse_branch} and \ref{lem:converge}, where we construct a uniformly contracting family of inverse branches, whose compositions converge to a holomorphic function $A_\nu$ that gives a unique point with the desired orbit for $c_+$. In Proposition~\ref{lem:parameter_solution}, we then encode this information into our family $f_{t,\lambda}$ by defining \(\lambda = \lambda_\nu(t)\) as the holomorphic solution to $A_\nu=c_{+,3}$, where $c_{+,3}$ is the coordinate of $f^3_{t,\lambda}(c_+)$ after rescaling.

Finally, Section~\ref{sec:final} completes the proof of Theorem~\ref{thm:main}.
The values $\eta_F(c_\pm)$ can be computed explicitly by the itinerary of the projection of critical orbits onto this finite tree, and we show that $\eta_F(c_-) = 2/3$ while we can choose the itinerary of $c_+$ so that $\eta_F(c_+)$ is transcendental; see Proposition~\ref{lem:critical_height}.

\subsection*{AI usage statement}
The mathematical ideas and the construction are due to the authors.
AI tools were used in this research to assist and verify computations, convert hand-drawn figures into TikZ code, and correct grammar and phrasing. 
%All propositions and lemmas in Sections~\ref{sec:rescaling} and~\ref{sec:contraction} except Lemma~\ref{lem:c-_itinerary} have been formalized in Lean~4 with AI assistance. The corresponding code is available at \url{https://github.com/will1491/lyapunov-transcendence}.

\section{Moving frames and rescaling limits}\label{subsec:mf}
In this section, we briefly recall the notion of moving frames and rescaling limits, and refer the readers to \cite{Kiw15} for more details. 
%In \S~\ref{subsec:qf}, we consider a specific quadratic family, and describe its dynamics on a finite tree of spheres.

\subsection*{Moving frames} As in Shishikura and Kiwi \cite[\S 1.2]{Kiw15}, a {\em moving frame} is a holomorphic family $\{M_t\}$ of rational maps of degree $1$, i.e., M\"obius maps. Two moving frames $M_t, L_t$ are said to be {\em equivalent} if $L_t^{-1} \circ M_t$ converges to a M\"obius map as $t \to 0$.
More generally, given two moving frames $M_t$ and $L_t$, represent $L_t^{-1}\circ M_t$ by a $2\times 2$ matrix $A(t)$ whose entries are holomorphic at $0$ and at least one of whose entries is nonzero at $0$.
We define the distance between their equivalence classes by the order of vanishing at $0$ of the determinant of $A$
\begin{equation}
    d([M_t],[L_t])=\operatorname{ord}_0(\det A(t)).\label{eq:dis}
\end{equation}
This distance is independent of the normalized matrix and of the representatives of the two moving frames. In particular, it vanishes precisely when the two moving frames are equivalent.

\subsection*{A finite tree of spheres}
Let $\mathcal V$ be a finite collection of equivalent classes of moving frames.
The metric \eqref{eq:dis} equips $\mathcal V$ with a tree structure $\mathcal{T}$. By enlarging the vertex set $\mathcal{V}$ if necessary, we assume that all branch points in $\mathcal{T}$ are contained in $\mathcal{V}$.

To each vertex $v$ we associate a copy $\widehat\C_v$ of $\Proj^1_\C$ and choose a representative frame $M_{v,t}$. For each edge $[v,w]$, there are unique points $a_v(w)\in \widehat\C_v$ and $a_w(v)\in \widehat\C_w$ such that
$$
  M_{v,t}^{-1}\circ M_{w,t}\longrightarrow a_v(w)
  \qquad\text{locally uniformly on } \widehat\C_w - \{a_w(v)\}.
$$
We attach $\widehat\C_v$ and $\widehat\C_w$ by joining an edge connecting $a_v(w) \in \widehat\C_v$ with $a_w(v) \in \widehat\C_w$.
Note that distinct edges incident to $v$ have distinct attaching points on $\widehat\C_v$.
We denote 
$$
A_v := \{a_v(w) : w \text{ is adjacent to } v\} \subseteq \widehat\C_v.
$$
The resulting object is the \emph{tree of spheres associated to $\mathcal V$}. We say that it has \emph{unit edge lengths} if $d(v,w)=1$ for every edge $[v,w]$ of $\mathcal{T}$.

\subsection*{The action of rational maps}
Let $f_t$ be a holomorphic family of rational maps of degree $\geq 2$.
Let $L_t, M_t$ be two moving frames. We say $f_t$ maps $M_t$ to $L_t$ if 
$$
L_t^{-1} \circ f_t \circ M_t \to g
$$
for some non-constant rational map $g: \Proj^1_\C \rightarrow \Proj^1_\C$, with uniform convergence on compact subsets outside some finite set.
Note that equivalent moving frames are mapped to equivalent moving frames, and for each moving frame $M_t$, there exists a unique moving frame up to equivalence $L_t$ such that $f_t$ maps $M_t$ to $L_t$; see \cite[Lemma 3.7]{Kiw15}. 

A moving frame $M_t$ is a {\em rescaling} for $f_t$ if there exists an integer $q\geq 1$ and a degree $d'\geq 2$ rational map $g: \Proj^1_\C \rightarrow \Proj^1_\C$ and a finite set $S$ so that
$$
M_t^{-1} \circ f^q_t \circ M_t \to g
$$
uniformly on compact subsets of $\Proj^1_\C - S$. 
The smallest such finite set $S$ is called the {\em holes} of the rescaling limit.
The rational map $g$ is called a {\em rescaling limit} for $f_t$ with respect to the rescaling $M_t$. The minimal $q$ is the period of the rescaling $M_t$.

Let $\mathcal T$ be a finite tree of spheres. Suppose that the vertex set is forward invariant under $f_t$, the action on moving frames induces a map on the vertex set.

\subsection*{Critical itinerary}
To describe the orbit of a critical point, we project each of its iterates onto $\mathcal T$.

Let $z_t$ be a meromorphic function.
Suppose that $\mathcal{T}$ is a finite tree of spheres with unit edge lengths.
For each vertex $v$, let
$$
  z_v := \lim_{t\to0} M_{v,t}^{-1}(z_t) \in \widehat{\C}_v.
$$
Since $\mathcal{T}$ has unit edge lengths, there is a unique vertex $v \in \mathcal{V}$ such that $z_v\notin A_v$. We call $v$ the \emph{projection vertex} of $z_t$ onto $\mathcal T$ and denote it by $\pi_{\mathcal T}(z_t)$. We also call the point $z_v\in\widehat\C_v - A_v$ the {\em projection} of $z$ onto $\mathcal{T}$, and denote it by $\tau_\mathcal{T}(z_t)$.

Let $c_t$ be a  critical point of $f_t$. Its \emph{itinerary relative to $\mathcal T$} is the sequence of vertices
$$
  \iota_{\mathcal T}(c_t)
  := \bigl(\pi_{\mathcal T}(f_t^{\circ n}(c_t))\bigr)_{n\ge0}.
$$
Note that this definition applies to any finite tree of spheres with unit edge lengths, regardless of whether or not its vertex set is forward invariant under $f_t$.

\section{A quadratic family}\label{sec:rescaling}
In this section, we study the action of a family of quadratic rational maps on the finite tree of spheres shown in Figure~\ref{fig:moving-frames}. 
We construct the family so that its critical points have the following behavior.
\begin{itemize}
    \item One critical point projects to a sphere of period two whose first return map is a rescaling limit of the family.
    \item The other critical point projects to a sphere that is mapped to the two-cycle of spheres after three iterations.
\end{itemize}

To realize this configuration, we consider the two-parameter algebraic family
\begin{equation}
    f_{t, \lambda}(z) = (1+az)\frac{z-t^2}{z+t^2}, \quad a = a(t, \lambda) = -1 - 2\sqrt2 t - 8 t^2 + \lambda t^3.
\label{eq:f}
\end{equation}
We remark that the coefficients of $a(t,\lambda)$ up to order $t^2$ are recursively computed to obtain the prescribed dynamics, and leaving $\lambda$ as a free parameter.
For any function $\lambda = \lambda(t)$ holomorphic near $t = 0$ with $\lambda(0) = \lambda_0 \neq 0$, this gives a holomorphic family $f_{t, \lambda(t)}$ of quadratic rational maps with prescribed dynamics on a punctured neighborhood of $t=0$.
We will later use this freedom to realize any `admissible' itinerary for the marked critical point in \S~\ref{sec:contraction}. A suitable choice of itinerary will then yield a transcendental Lyapunov exponent.

\subsection*{Critical points}
A simple computation shows that the two critical points are
\begin{align*}
     c_+ &= -t^2+ t\sqrt{2t^2-\frac{2}{a}} = \sqrt{2}t-3t^2-\frac{\sqrt{2}}{2}t^3+ O(t^4); \\
     c_- &= -t^2- t\sqrt{2t^2-\frac{2}{a}} = -\sqrt{2}t + O(t^2).
\end{align*}

\subsection*{Action on a tree of spheres}
\begin{figure}[ht!]
\centering
\resizebox{0.95\linewidth}{!}{%
\begin{tikzpicture}[
    x=1cm,y=1cm,
    bubble/.style={
        circle,
        draw=black,
        line width=0.5pt,
        minimum size=2.35cm,
        inner sep=0pt,
        outer sep=0pt
    },
    frame name/.style={
        font=\footnotesize,
        align=center,
        inner sep=0pt
    },
    sphere front/.style={
        draw=black,
        line width=0.30pt
    },
    sphere back/.style={
        draw=black,
        line width=0.30pt,
        dash pattern=on 1.2pt off 1.2pt
    },
    dynamics/.style={
        -{Latex[length=2mm,width=1.3mm]},
        line width=0.6pt,
        shorten <=1pt,
        shorten >=1pt
    },
    attachment/.style={
        draw=black!65,
        line width=0.4pt,
        dash pattern=on 2pt off 2pt
    },
    map label/.style={
        font=\footnotesize,
        fill=white,
        inner sep=2pt
    },
    point label/.style={
        font=\scriptsize,
        fill=white,
        inner sep=1pt
    },
    legend text/.style={
        font=\footnotesize,
        anchor=west,
        inner sep=0pt
    },
    formula legend/.style={
        draw=black!50,
        line width=0.4pt,
        rounded corners=2pt,
        fill=white,
        inner sep=6pt,
        anchor=north east
    }
]

\node[bubble,fill=white]   (I) at ( 0.0, 3.9) {};
\node[bubble,fill=mfGreen] (M) at (-2.8, 0.0) {};
\node[bubble,fill=mfGreen] (N) at ( 2.8, 0.0) {};

\node[bubble,fill=mfBlue]  (L) at (-5.0,-3.2) {};
\node[bubble,fill=white]   (S) at ( 0.0,-3.4) {};
\node[bubble,fill=white]   (A) at ( 5.0,-3.2) {};

\node[bubble,fill=mfBlue]  (V) at ( 0.0,-7.2) {};
\node[bubble,fill=mfBlue]  (W) at ( 5.0,-6.5) {};

\foreach \sphere in {I,M,N,L,S,A,V,W} {
    \begin{scope}[shift={(\sphere.center)}]
        \draw[sphere back]
            (-1.175,0)
            arc[start angle=180,end angle=0,x radius=1.175cm,y radius=0.18cm];
        \draw[sphere front]
            (-1.175,0)
            arc[start angle=180,end angle=360,x radius=1.175cm,y radius=0.18cm];
    \end{scope}
}

\node[frame name] at (I) {$\bm{M}_{0,t}$};
\node[frame name] at (M) {$\bm{M}_{1,t}$};
\node[frame name] at (N) {$\bm{M}_{2,t}$};

\node[frame name] at (L) {$\bm{M}_{3,t}$};
\node[frame name] at (S) {$\bm{M}_{6,t}$};
\node[frame name] at (A) {$\bm{M}_{7,t}$};

\node[frame name] at (V) {$\bm{M}_{5,t}$};
\node[frame name] at (W) {$\bm{M}_{4,t}$};

\begin{scope}[
    point label/.append style={
        fill=none,
        inner sep=0pt,
        outer sep=0pt
    }
]

\def\attachmentLabelGap{2pt}

\draw[attachment] (I.225) -- (M.70);
\draw[attachment] (I.315) -- (N.110);
\draw[attachment] (M.235) -- (L.60);
\draw[attachment] (M.305) -- (S.135);
\draw[attachment] (N.305) -- (A.125);
\draw[attachment] (S.270) -- (V.90);
\draw[attachment] (A.270) -- (W.90);

\node[point label,anchor=north east]
    at ([shift={(215:\attachmentLabelGap)}]I.215)
    {$0$};

\node[point label,anchor=north west]
    at ([shift={(325:\attachmentLabelGap)}]I.325)
    {$1$};

\node[point label,anchor=north east]
    at ([shift={(225:\attachmentLabelGap)}]M.225)
    {$\sqrt{2}$};

\node[point label,anchor=north west]
    at ([shift={(295:\attachmentLabelGap)}]M.295)
    {$0$};

\node[point label,anchor=north west]
    at ([shift={(315:\attachmentLabelGap)}]N.315)
    {$-2\sqrt{2}$};

\node[point label,anchor=north west]
    at ([shift={(280:\attachmentLabelGap)}]S.280)
    {$1$};

\node[point label,anchor=north west]
    at ([shift={(280:\attachmentLabelGap)}]A.280)
    {$-1$};

\end{scope}

\draw[dynamics]
    (I.145)
    .. controls (-2.2,5.65) and (0.1,6.1) ..
    node[map label,pos=.52,above=2pt] {$1-z$}
    (I.65);

\draw[dynamics]
    (M.40)
    .. controls (-0.9,1.6) and (0.9,1.6) ..
    node[map label,above=2pt]
        {$\displaystyle -z-\frac{2}{z}$}
    (N.140);

\draw[dynamics]
    (N.220)
    .. controls (0.9,-1.65) and (-0.9,-1.65) ..
    node[map label,below=2pt]
        {$-z-2\sqrt{2}$}
    (M.320);

\draw[dynamics]
    (L.270)
    .. controls (-5.0,-6.4) and (-4.2,-9.15) ..
    (-1.8,-9.15)
    .. controls (0.4,-9.15) and (5.7,-9.15) ..
    node[map label,pos=.43,below=2pt]
        {$\displaystyle -\frac{z^2+6z+11}{\sqrt{2}}$}
    (W.300);

\draw[dynamics]
    (W.210)
    .. controls (3.25,-6.67) and (2.25,-6.57) ..
    node[map label,pos=.60,above=2pt]
        {$-z+\lambda+18\sqrt{2}$}
    (V.20);

\draw[dynamics]
    (V.145)
    .. controls (-2.75,-5.3) and (-2.8,-2.8) ..
    node[map label,pos=.52,left=2pt]
        {$\displaystyle \frac{z}{2}$}
    (M.270);

\node[formula legend] at (8.3,5.4) {%
{\small
$\begin{array}{@{}l@{}}
M_{0,t}(z)=z\\[3pt]
M_{1,t}(z)=tz\\[3pt]
M_{2,t}(z)=1+tz\\[3pt]
M_{3,t}(z)=\sqrt{2}\,t+t^2z\\[3pt]
M_{4,t}(z)=1-2\sqrt{2}\,t-t^2+t^3z\\[3pt]
M_{5,t}(z)=t^2+t^3z\\[3pt]
M_{6,t}(z)=t^2z\\[3pt]
M_{7,t}(z)=1-2\sqrt{2}\,t+t^2z
\end{array}$}
};

\node[
    anchor=north,
    font=\footnotesize,
    inner sep=0pt,
    outer sep=0pt
] at ([yshift=-5mm]current bounding box.south) {%
    \begingroup
    \setlength{\fboxsep}{0pt}%
    \setlength{\fboxrule}{0.35pt}%
    \raisebox{0.15ex}{%
        \fcolorbox{black!55}{mfGreen}{%
            \rule{0pt}{1.2ex}\rule{1.2ex}{0pt}%
        }%
    }%
    \hspace{0.45em}$R$%
    \hspace{1.6em}%
    \raisebox{0.15ex}{%
        \fcolorbox{black!55}{mfBlue}{%
            \rule{0pt}{1.2ex}\rule{1.2ex}{0pt}%
        }%
    }%
    \hspace{0.45em}$E_{\lambda}$%
    \endgroup
};

\end{tikzpicture}%
}
\caption{The dynamics of $f_{t, \lambda}$ on the finite tree of spheres. Note that this finite tree of sphere has unit edge lengths.}
\label{fig:moving-frames}
\end{figure}
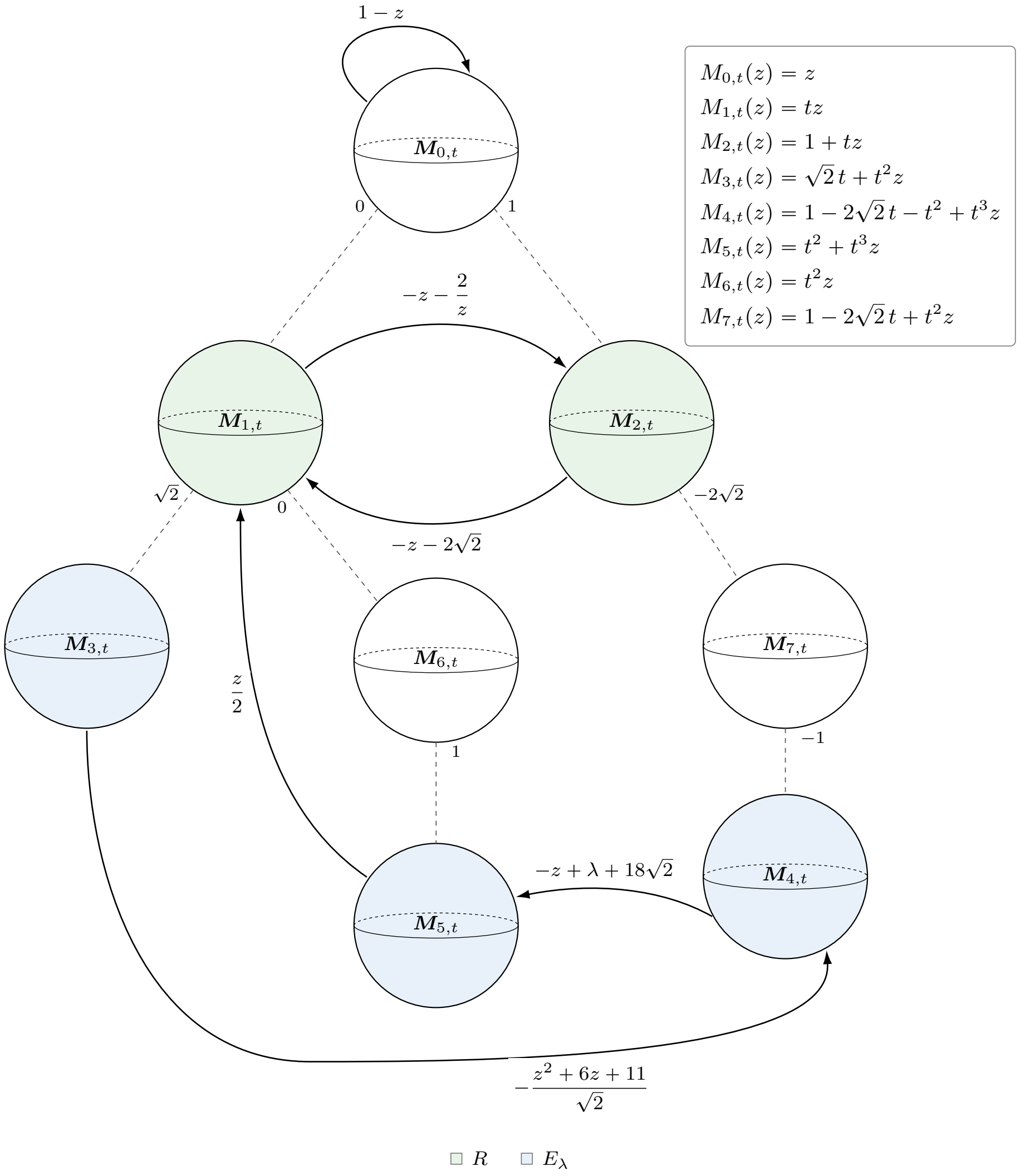

We describe the geometry of the construction using the moving frames $M_{i,t}$, $0\leq i\leq 7$, shown in Figure~\ref{fig:moving-frames}.
We denote this finite tree of spheres by $\mathcal{T}$, and its vertices by $\mathcal{V} = \{0,1,..., 7\}$.

In Figure~\ref{fig:moving-frames}, the dashed edges record the relative positions of the moving frames. A label $p$ beside $M_{i,t}$ on a dashed edge joining $M_{i,t}$ to $M_{j,t}$ means that
\[
M_{i,t}^{-1}\circ M_{j,t}(z)\to p
\]
as $t\to0$, locally uniformly on $\mathbb C = \widehat\C - \{\infty\}$. For example, $M_{1,t}^{-1}\circ M_{3,t}(z)=\sqrt{2}+tz\to\sqrt{2}$.
The solid arrows record the action of $f_{t,\lambda}$ on the moving frames. Specifically, an arrow from $M_{i,t}$ to $M_{j,t}$ labeled by $g_\lambda$ means that
\[
M_{j,t}^{-1}\circ f_{t,\lambda}\circ M_{i,t}(z)\to g_\lambda(z)
\]
as $t\to0$, locally uniformly in $(z,\lambda)\in(\mathbb{P}^1_{\mathbb{C}}- S_{ij})\times\mathbb{C}$, where $S_{ij}$ is the finite set of holes as in \cite[Lemma 4.2]{DeM05}. For example, the arrow from $M_{4,t}$ to $M_{5,t}$ represents the limit $M_{5,t}^{-1}\circ f_{t,\lambda}\circ M_{4,t}(z) \to g_\lambda(z)=-z+\lambda+18\sqrt2$ as $t\to0$, locally uniformly in $(z,\lambda)\in \C\times\C$.

We record two important rescaling limits $R$ and $E_\lambda$ below, which will be useful in the next section for describing the critical orbit of $c_+$. The relevant moving frames for their actions are colored in distinct colors as shown in Figure~\ref{fig:moving-frames}.

\begin{prop}\label{lem:rescalinglimit}
    Let $M_{1,t}(z) = tz$ and let $M_{3,t}(z) = \sqrt{2}t+t^2z$. Then as $t \to 0$, we have
    \begin{equation}
        R_{t,\lambda}(z) := M_{1,t}^{-1}\circ f_{t, \lambda}^2 \circ M_{1,t}(z) = \frac{f_{t, \lambda}^2(tz)}{t} \to R(z) = z+ \frac{2}{z} - 2\sqrt{2}
    \label{eq:R}
    \end{equation}
    locally uniformly in $(z,\lambda)\in (\C-\{0\})\times\C$, and
    \begin{equation}
        E_{t,\lambda}(z):=M_{1,t}^{-1}\circ f_{t, \lambda}^3 \circ M_{3,t}(z) = \frac{f_{t, \lambda}^3(\sqrt{2}t+t^2z)}{t} \to E_{\lambda}(z) = \frac{\lambda}{2} + \frac{19\sqrt{2}}{2} + \frac{(z+3)^2}{2\sqrt{2}}
    \label{eq:E}
    \end{equation}
    locally uniformly in $(z,\lambda)\in \C\times\C$.
\end{prop}

\begin{proof} 
Direct computation verifies the solid arrows in Figure~\ref{fig:moving-frames}, locally uniformly in $(z,\lambda)$. Composing these limits along $M_{1,t} \to M_{2,t} \to M_{1,t}$ and $M_{3,t} \to M_{4,t} \to M_{5,t} \to M_{1,t}$ gives $R_{t,\lambda} \to R$ and $E_{t,\lambda} \to E_\lambda$ respectively.
\end{proof}

\subsection*{Admissible critical itinerary}
Recall that the finite tree of spheres and its vertices in Figure~\ref{fig:moving-frames} are denoted by $\mathcal{T}$ and $\mathcal{V} = \{0,1,...,7\}$.
The two critical points are $c_\pm(t) = -t^2 \pm t\sqrt{2t^2-\frac{2}{a}}$.
We now describe the critical itineraries for $c_\pm$.

\begin{lem}\label{lem:c-_itinerary}
    For any function $\lambda = \lambda(t)$ holomorphic near $t = 0$ with $\lambda(0) = \lambda_0 \neq 0$, the itinerary of $c_-$ is 
    $$
    \iota_\mathcal{T}(c_-(t)) = 12121212....
    $$
    More precisely, this means that
    $$
    \pi_\mathcal{T}(f_{t, \lambda(t)}^n(c_-(t))) = \begin{cases}
        1 &\text{if $n$ is even}\\
        2 &\text{if $n$ is odd}
    \end{cases}.    
    $$
\end{lem}
\begin{proof}
    First note that for $c_-(t)$, we have $\pi_\mathcal{T}(c_-) = 1$. The corresponding projection is
    $$
    \tau_\mathcal{T}(c_-):= \lim_{t\to 0} M_{1,t}^{-1}(c_-(t)) = -\sqrt{2} \in \widehat\C - \{0, \sqrt{2}, \infty\}
    $$
    By Proposition~\ref{lem:rescalinglimit}, the holes of the rescaling limit $R$ is $\{0, \infty\}$.
    Note that it is easy to see that the orbit of $-\sqrt{2}$ under $R$ are all negative, and therefore is disjoint from $\{0, \sqrt{2}, \infty\}$. Thus, we conclude that
    $$
    \pi_\mathcal{T}(f_{t, \lambda(t)}^n(c_-(t))) = \begin{cases}
        1 &\text{if $n$ is even}\\
        2 &\text{if $n$ is odd}
    \end{cases}.    
    $$
\end{proof}

The itinerary of the other critical point, $c_+$, depends on the choice of $\lambda(t)$.
To define admissibility, we denote the word
$$
w_n = (12)^n345.
$$
\begin{defn}\label{defn:it}
To describe the itinerary of $c_+$, we call a sequence $\nu=(\nu_n)_{n\geq 0}^k$, $k \in \N \cup \{\infty\}$ an \emph{auxiliary admissible sequence} if $\nu_0=3$ and $\nu_n\in\{1,2\}$ for every $n\geq 1$.
We define an {\em admissible itinerary} as
$$
\iota(\nu)= 345w_{\nu_0}w_{\nu_1}w_{\nu_2}\cdots .
$$
If $k \in \N$, then $\iota(\nu)$ is a finite sequence, and we call it the {\em finite admissible itinerary}. Otherwise, it is an {\em infinite admissible itinerary}.
\end{defn}

To explain and motivate the notion of admissibility, we briefly describe the dynamics of $c_+$ with itinerary $\iota(\nu)$ and explain why it is natural.
First note that we have $\pi_\mathcal{T}(c_+) = 3$, with the corresponding projection being $\lim_{t\to 0} M_{3,t}^{-1}(c_+(t)) = -3 \in \widehat\C - \{\infty\}$. Thus by Proposition~\ref{lem:rescalinglimit}, the itinerary of $c_+$ starts with $345$ (for any holomorphic function $\lambda$). 
By the rescaling limit at $M_{1,t}$, the orbit of projection of $c_+$ then travels between the two spheres corresponding to $M_{1,t}$ and $M_{2,t}$ $\nu_i$ times before reaching $\sqrt{2}+O(t)$ on the sphere for $M_{1,t}$, and thus projects to a point on the sphere for $M_{3,t}$. Its itinerary reads $M_{3,t}\to M_{4,t}\to M_{5,t}\to M_{1,t}$ by Proposition~\ref{lem:rescalinglimit} again, which explains why every $w_{\nu_i}$ ends with $345$.

We remark that although we will not do it here, for each finite admissible itinerary $\iota(\nu)$, it is possible to explicitly construct a polynomial $\lambda(t)$ with $\lambda(0)\neq 0$ by solving for its coefficients recursively, so that the resulting itinerary of $c_+$ for $f_{t,\lambda(t)}$ begins with $\iota(\nu)$.

\section{Realization of admissible itineraries}
\label{sec:contraction}
In this section, following the notations in Section~\ref{sec:rescaling}, we show that for each (infinite) admissible itinerary, we can realize it as the itinerary of $c_+$.
Recall that the definition of admissible itineraries is in Definition~\ref{defn:it}.

%For each $n\in\N$, we define the word $W_n:=(10)^n102$. To simplify the description of the itinerary of $c_+$, we introduce an auxiliary sequence $\nu=(\nu_n)_{n\in\N}$ with $\nu_0 = 3$, and $\nu_n \in \{1,2\}$ for $n \geq 1$. Then we define the order itinerary function $\It$ of $c_+$ as
%\[
%\It(\nu)=102W_{\nu_0} W_{\nu_1} W_{\nu_2}\cdots.
%\]

\begin{theorem}
\label{thm:order}
    For any infinite auxiliary admissible sequence $\nu$, there exists a holomorphic function $\lambda=\lambda_\nu(t)$ near $t = 0$ with $\lambda(0) = \lambda_0 \neq 0$ such that 
    \begin{itemize}
        \item the itinerary of $c_+$ is $\iota(\nu)$;
        \item the itinerary of $c_-$ is $12121212\cdots$.
    \end{itemize}
\end{theorem}

\subsection{Rescaling limit at \texorpdfstring{$M_{1,t}$}{M\_1,t}}
To achieve the realization, we study the rescaling limit at $M_{1,t}$.
First, we define $\alpha_n, n \geq 0$ inductively so that $\alpha_0 = \sqrt{2}$, and $\alpha_{n+1}$ is the unique point with $\alpha_{n+1} > \sqrt{2}$ and $R(\alpha_{n+1}) = \alpha_n$. This gives
\[
\alpha_n\xrightarrow{R}\alpha_{n-1}\xrightarrow{R}\cdots\xrightarrow{R}\alpha_0=\sqrt2.
\]

We define, in $M_{1,t}$ coordinate, 
\begin{equation}
    c_{+,3}(t, \lambda) = M_{1,t}^{-1}(f_{t,\lambda}^3(c_+)) =  \frac{f_{t,\lambda}^3(c_+)}{t} = \frac{f_{t,\lambda}^3(\sqrt{2}t-3t^2 + O(t^3))}{t}.
\label{eq:psi}
\end{equation}
By Proposition~\ref{lem:rescalinglimit}, $c_{+,3}(t, \lambda)$ is holomorphic near $t = 0$, and a simple computation gives
$$
    c_{+,3}(0, \lambda) = \frac{\lambda}{2} + \frac{19\sqrt{2}}{2}.
$$
Note that $c_{+,3}(0, \lambda)$ is the projection of $f^3_{t,\lambda}(c_+)$ onto the finite tree of spheres $\mathcal{T}$. 

We define $\lambda_0 = 2\alpha_3 - 19\sqrt{2}$ so that
$$
c_{+,3}(0, \lambda_0) = \alpha_3.
$$
By Equation~\eqref{eq:E}, this implies that
$$
E_{\lambda_0}(z) = \alpha_3 + \frac{(z+3)^2}{2\sqrt{2}}.
$$

%The definition of $c_{+,3}$ is used in Proposition~\ref{lem:parameter_solution}, where we encode the itinerary $\iota(\nu)$ into $c_+$ or $c_{+,3}$ by solving for the holomorphic function $\lambda_\nu(t)$ satisfying $A_\nu(t,\lambda)=c_{+,3}(t,\lambda)$. Here, $A_\nu(t,\lambda)$ is constructed by taking the limit in Lemmas \ref{lem:inverse_branch} and \ref{lem:converge} as the function giving the unique point whose forward orbit realizes the prescribed itinerary of $c_+$.

\begin{figure}[H]
\centering
\resizebox{0.95\linewidth}{!}{%
\begin{tikzpicture}[
    x=1cm,y=1cm,
    target/.style={
        circle,
        draw=black,
        line width=0.5pt,
        minimum size=2.50cm,
        inner sep=0pt,
        outer sep=0pt,
        fill=mfGreen
    },
    outer neighborhood/.style={
        circle,
        draw=black!60,
        line width=0.4pt,
        dash pattern=on 2pt off 2pt,
        minimum size=3.70cm,
        inner sep=0pt,
        outer sep=0pt,
        fill=none
    },
    chosen/.style={
        circle,
        draw=black!75,
        line width=0.4pt,
        minimum size=0.32cm,
        inner sep=0pt,
        outer sep=0pt,
        fill=mfGreen,
        font=\scriptsize
    },
    chosen outer/.style={
        circle,
        draw=black!60,
        line width=0.35pt,
        dash pattern=on 1.2pt off 1.2pt,
        minimum size=0.60cm,
        inner sep=0pt,
        outer sep=0pt,
        fill=none
    },
    dynamics/.style={
        -{Latex[length=2mm,width=1.3mm]},
        line width=0.65pt,
        shorten <=1pt,
        shorten >=1pt
    },
    map label/.style={
        font=\small,
        fill=none,
        inner sep=1pt
    },
    note/.style={
        font=\footnotesize,
        align=center,
        inner sep=1pt
    },
    radius line/.style={
        draw=black!60,
        line width=0.4pt,
        dash pattern=on 2pt off 2pt
    },
    map key/.style={
        draw=black!40,
        line width=0.35pt,
        fill=white,
        inner sep=5pt,
        font=\footnotesize,
        anchor=north east
    }
]

\node[
    circle,
    draw=black,
    line width=0.5pt,
    minimum size=1.90cm,
    inner sep=0pt,
    outer sep=0pt,
    fill=mfBlue
] (D) at (1.8,0) {};

\draw[radius line]
    (D.center) --
    node[note,pos=.50,below=2pt] {$\sim t^2$}
    (D.west);

\fill[black] (D.center) circle[radius=1.1pt];
\node[note,above=3pt] at (D.center) {$t$};

\node[chosen] (U1) at (2.20,0.42) {$1$};
\node[chosen] (U2) at (2.12,-0.38) {$2$};

\node[chosen outer] (U1outer) at (U1.center) {};
\node[chosen outer] (U2outer) at (U2.center) {};

\node[note] (chosenScaleTwo) at (3.35,0.15) {$\sim t^2$};

\draw[draw=black!55,line width=0.35pt]
    (U2outer.35) -- (chosenScaleTwo.south west);

\node[note] (tinyScale) at (2.85,-1.08) {$\sim t^3$};

\draw[draw=black!55,line width=0.35pt]
    (U2.south) -- (tinyScale.north west);

\node[target,fill=mfBlue] (a0) at (5.0,2.5) {};
\node[target]             (a1) at (8.6,2.5) {};
\node[target]             (a2) at (12.6,2.5) {};

\node[outer neighborhood] (a1outer) at (a1.center) {};
\node[outer neighborhood] (a2outer) at (a2.center) {};

\foreach \disk/\outerdisk in {a1/a1outer,a2/a2outer} {
    \draw[radius line]
        (\disk.center) --
        node[
            note,
            pos=.81,
            xshift=-2mm,
            yshift=-2mm
        ] {$\sim 1$}
        (\outerdisk.315);
}

\foreach \disk/\centerlabel in {
    a0/{\sqrt{2}},
    a1/{\alpha_1},
    a2/{\alpha_2}
} {
    \draw[radius line]
        (\disk.center) --
        node[note,pos=.50,above=2pt] {$\sim t$}
        (\disk.east);

    \fill[black]
        (\disk.center) circle[radius=1.1pt];

    \node[note,font=\small,left=4pt]
        at (\disk.center) {$\centerlabel$};
}

\draw[dynamics]
    (a2.135)
    .. controls (11.25,4.85) and (10.00,4.85) ..
    node[map label,pos=.50,above=5pt] {$g^2_{t,\lambda}$}
    (a1.45);

\draw[dynamics]
    (a1.135)
    .. controls (7.20,4.85) and (6.40,4.85) ..
    node[map label,pos=.50,above=5pt] {$g^2_{t,\lambda}$}
    (a0.45);

\draw[dynamics]
    (a0.150)
    .. controls (3.35,4.45) and (1.50,3.80) ..
    node[map label,pos=.38,above=5pt] {$g^2_{t,\lambda}$}
    (D.95);

\draw[dynamics]
    (U1outer.east)
    .. controls (4.0,0.65)
       and ([xshift=-0.525cm]a1outer.240) ..
    node[map label,pos=.34,above=4pt] {$g_{t,\lambda}$}
    (a1outer.240);

\draw[dynamics]
    (U2outer.340)
    .. controls (6.4,-1.05) and (11.8,-0.65) ..
    node[map label,pos=.57,above=4pt] {$g_{t,\lambda}$}
    (a2outer.270);

\node[map key] at (14.45,-1.15) {%
    $\begin{aligned}
        g_{t,\lambda}
        &=M_{1,t}^{-1}\circ f_{t,\lambda}\circ M_{1,t}\\[2pt]
        g^2_{t,\lambda}&=R_{t,\lambda}
    \end{aligned}$
};

\end{tikzpicture}%
}
\caption{Local choices in the $M_{1,t}$ coordinate.}
\label{fig:local-choice}
\end{figure}
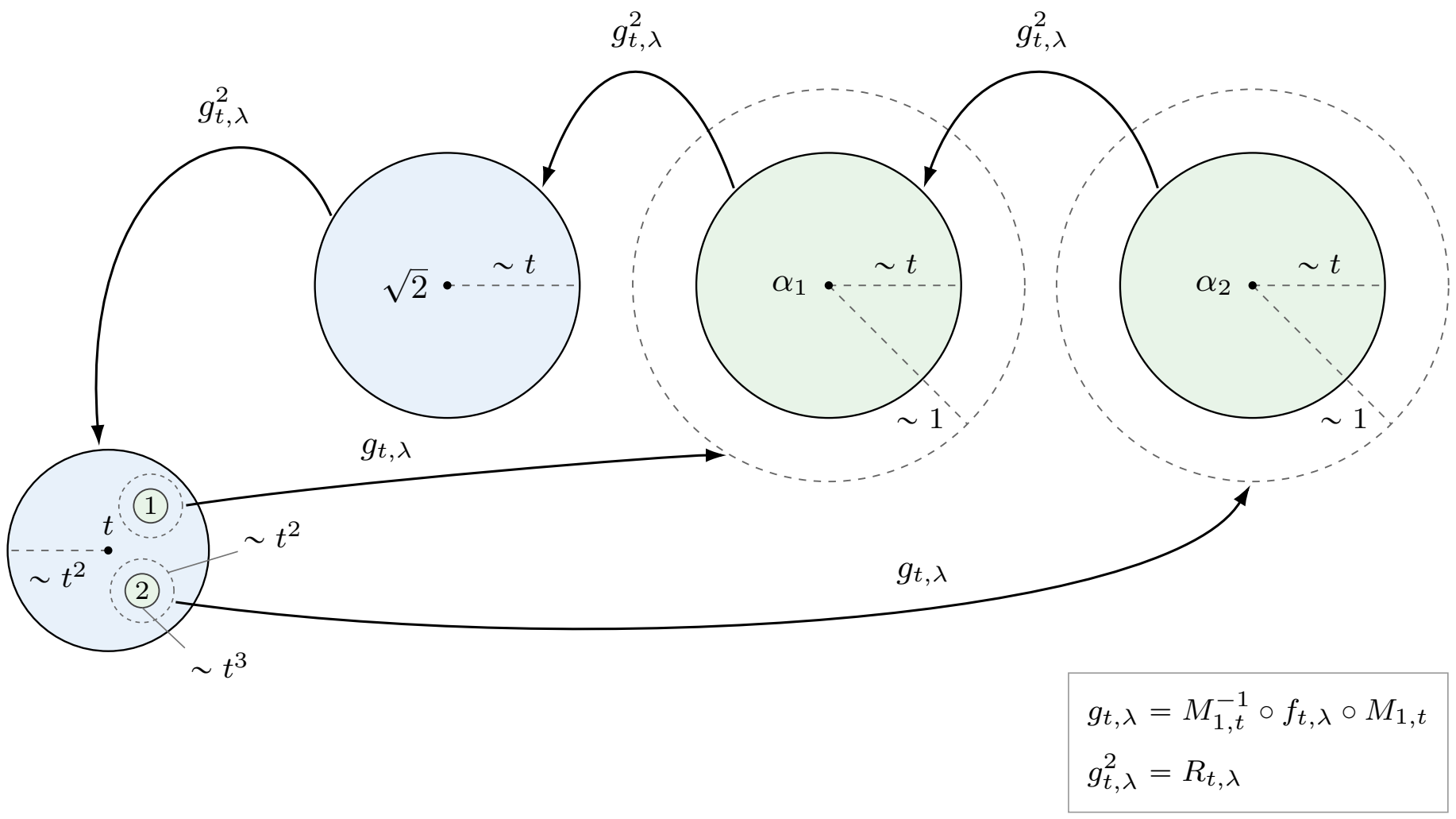

Figure~\ref{fig:local-choice} illustrates the local choices when constructing the itinerary of $c_+$ in the \(M_{1,t}\) coordinate. Define
$$
g_{t,\lambda}=M_{1,t}^{-1}\circ f_{t,\lambda}\circ M_{1,t}.
$$
Note that $g_{t,\lambda}^2 = R_{t,\lambda}$, where $R_{t,\lambda} = M_{1,t}^{-1}\circ f_{t, \lambda}^2 \circ M_{1,t}$ as in Proposition~\ref{lem:rescalinglimit}.
Then for $j\in\{1,2\}$,
\[
g^{2j}_{t,\lambda}(\alpha_j+O(t))=\sqrt{2}+O(t), \quad\text{and }\quad g^2_{t,\lambda}(\sqrt{2}+O(t)) = t+O(t^2).
\]
Finally, $g_{t,\lambda}$ maps the two dashed subregions of radius \(\sim t^2\) labeled \(j \in \{1,2\}\) within $t+O(t^2)$ to $\alpha_j+O(1)$.

\subsection{Uniform contraction and finite admissible itinerary}
Consider the map 
\begin{align}
H_{n, t, \lambda}(z) &= g^{2n+3}_{t,\lambda}(\alpha_n+tz) = \frac{1}{t}f_{t,\lambda}^{2n+3}(\alpha_nt+t^2z)  \label{eq:H}\\
&= E_{t,\lambda}\left(\frac{R_{t,\lambda}^n(\alpha_n+tz)-\sqrt{2}}{t}\right) \notag
\end{align}
Since $R^n(\alpha_n) = \alpha_0 = \sqrt{2}$, we see that $H_{n, t, \lambda}(z)$ is holomorphic near $t = 0$.

From Figure~\ref{fig:local-choice}, $g^{2n+3}_{t,\lambda}$ maps two small disks of diameter $\sim |t|$ near $\alpha_n$ onto $B(\alpha_1,r_0)\cup B(\alpha_2,r_0)$. Let $\Phi_{n,t,\lambda}$ denote this inverse branch of $g^{2n+3}_{t,\lambda}$ defined on $B(\alpha_1,r_0)\cup B(\alpha_2,r_0)$. We will see in Lemma~\ref{lem:inverse_branch} that the image of $\Phi_{n,t,\lambda}$ on each disk $B(\alpha_j,r_0)$, $j\in\{1,2\}$, is contained in $\overline{B(\alpha_n,\rho|t|)}$.
Thus, it is convenient to write $\Phi_{n,t,\lambda}(z) = \alpha_n+tW_{n,j}(t,\lambda,z)$ for $z \in B(\alpha_j, r_0)$. 

We prove this uniform contracting property of the inverse in the following lemma.
\begin{lem}[Uniform contraction]\label{lem:inverse_branch}
There exist $r_0,\rho,C>0$ and, for each $n\in\{1,2,3\}$ and $j\in\{1,2\}$, a holomorphic function $W_{n,j}(t,\lambda,z)$ for $t$ sufficiently small, $\lambda$ sufficiently close to $\lambda_0$, and $z\in B(\alpha_j,r_0)$, such that the maps
\[
\Phi_{n,t,\lambda}(z) = \alpha_n+tW_{n,j}(t,\lambda,z), \qquad z\in B(\alpha_j,r_0),
\]
gives a holomorphic map
\[
\Phi_{n,t,\lambda}: B(\alpha_1,r_0)\cup B(\alpha_2,r_0)\to B(\alpha_n,r_0),
\]
with
\[
\Phi_{n,t,\lambda}(B(\alpha_1,r_0)\cup B(\alpha_2,r_0)) \subseteq D_{n,t}:=\overline{B(\alpha_n,\rho|t|)}.
%D_{n,t}:=B(\alpha_n,\rho|t|)\quad (t\neq0), \qquad D_{n,0}:=\{\alpha_n\}.
\]
Moreover,
\begin{itemize}
    \item $H_{n,t,\lambda}\bigl(W_{n,j}(t,\lambda,z)\bigr)=z$ for all $z\in B(\alpha_j,r_0)$;
    \item $\sup_{z\in B(\alpha_1,r_0)\cup B(\alpha_2,r_0)}|\partial_z\Phi_{n,t,\lambda}(z)|\le C|t|$.
\end{itemize}
\end{lem}

\begin{proof}
Recall that $H_{n, t, \lambda}(w)$ is holomorphic near $t = 0$, and
\[
H_{n,0,\lambda}(w)=E_\lambda\left(\left.\partial_t R_{t,\lambda}^n(\alpha_n)\right|_{t=0} +(R^n)'(\alpha_n)w\right),
\]
where
\[
R(z) = z+ \frac{2}{z} - 2\sqrt{2}, \quad\text{and } 
E_\lambda(z) = \frac{\lambda}{2} + \frac{19\sqrt{2}}{2} + \frac{(z+3)^2}{2\sqrt{2}}.
\]

Since $R'(z)=1-\frac{2}{z^2}$, and $\alpha_k>\sqrt2$ for $k\ge1$, we have $(R^n)'(\alpha_n)\neq0$. Thus, $H_{n,0,\lambda}$ is a nonconstant quadratic polynomial in $w$ whose unique critical value is $\frac{\lambda}{2}+\frac{19\sqrt2}{2}$. Since $\lambda_0=2\alpha_3-19\sqrt2$, the unique critical value of $H_{n,0,\lambda_0}$ is $\alpha_3$. 

Thus, for each $n\in\{1,2,3\}$ and $j\in\{1,2\}$ there exists $w_{n,j}\in\C$ such that
\[
H_{n,0,\lambda_0}(w_{n,j})=\alpha_j, \quad\text{and } 
\partial_wH_{n,0,\lambda_0}(w_{n,j})\neq0.
\]

By the holomorphic implicit function theorem, there exists a holomorphic function $W_{n,j}(t,\lambda,z)$, defined near $(0,\lambda_0,\alpha_j)$, such that
\begin{equation}
W_{n,j}(0,\lambda_0,\alpha_j)=w_{n,j}, \quad\text{and } 
H_{n,t,\lambda}\bigl(W_{n,j}(t,\lambda,z)\bigr)=z.
\label{eq:inverse_branch}
\end{equation}

Since there are only finitely many pairs $(n,j)$, we may choose $r_0>0$ sufficiently small with $B(\alpha_1,r_0)\cap B(\alpha_2,r_0)=\emptyset$ and constants $\rho,C>0$ such that for $t$ near $0$, $\lambda$ near $\lambda_0$, and $z\in B(\alpha_j,r_0)$, each $W_{n,j}(t,\lambda,z)$ is holomorphic with
\begin{equation}
|W_{n,j}(t,\lambda,z)|\le \rho, \quad\text{and }
|\partial_zW_{n,j}(t,\lambda,z)|\le C.
\label{eq:contraction}
\end{equation}
Taking $t$ small enough, we may further assume that $\rho|t|<r_0$.

For $z\in B(\alpha_j,r_0)$, define
\[
\Phi_{n,t,\lambda}(z) = \alpha_n+tW_{n,j}(t,\lambda,z).
\]
Since $B(\alpha_1,r_0)$ and $B(\alpha_2,r_0)$ are disjoint, the two definitions combine to give a holomorphic map on $B(\alpha_1,r_0)\cup B(\alpha_2,r_0)$.

Moreover, from Equation~\eqref{eq:contraction},
\[
|\Phi_{n,t,\lambda}(z)-\alpha_n| \le \rho|t|<r_0, \quad\text{and }
|\partial_z\Phi_{n,t,\lambda}(z)|\le C|t|.
\]
Together with Equation~\eqref{eq:inverse_branch}, these establish all the desired conclusions.
\end{proof}

Let $\nu=(\nu_n)_{n\in\N}$ be a sequence with $\nu_0 = 3$, and $\nu_n \in \{1,2\}$ for $n \geq 1$. For each finite truncation $(\nu_n)_{n=0}^m$, we define
$$
A_{\nu, m} (t, \lambda) = \Phi_{\nu_0, t, \lambda}\circ \Phi_{\nu_1, t, \lambda} \circ ... \circ \Phi_{\nu_m, t, \lambda}(\alpha_{\nu_{m+1}}).
$$
More generally, for $k \leq m$, we define
\begin{equation}
    Y_{\nu, k,m}(t, \lambda) = \Phi_{\nu_k, t, \lambda}\circ \Phi_{\nu_{k+1}, t, \lambda} \circ ... \circ \Phi_{\nu_m, t, \lambda}(\alpha_{\nu_{m+1}}).
\label{eq:Y}
\end{equation}
Note that by definition,
\begin{align*}
    g^{2\nu_0+3}_{t,\lambda}(A_{\nu, m} (t, \lambda)) &= Y_{\nu,1,m}(t,\lambda)\in D_{\nu_1,t}\\
    g^{2\nu_1+3}_{t,\lambda}(Y_{\nu,1,m} (t, \lambda)) &= Y_{\nu,2,m}(t,\lambda)\in D_{\nu_2,t}\\
    &\vdotswithin{=}
\end{align*}
In particular,
\[
g^{2\sum_{i=0}^m\nu_i+3(m+1)}_{t,\lambda}(A_{\nu,m}(t,\lambda))=\alpha_{\nu_{m+1}}.
\]

By this computation, we note that if $\lambda(t)$ is defined implicitly by the equation $A_{\nu, m} (t, \lambda) = c_{+,3}(t, \lambda)$, then the itinerary of $c_+(t)$ of $f_{t, \lambda(t)}$ begins with the finite word $(345w_{\nu_0}w_{\nu_1}...w_{\nu_m})$.

\subsection{From finite to infinite itinerary}
In this subsection, we show that we can pass to the limit and realize the infinite itineraray $\nu$.

First, we use the uniform contraction to show that the sequence $A_{\nu,m}$ converges uniformly to a holomorphic function $A_\nu$ as $m \to \infty$.

\begin{lem}\label{lem:converge}
For $t$ sufficiently small and $\lambda$ close to $\lambda_0$, the sequence $A_{\nu,m}(t,\lambda)$ converges uniformly in $(t,\lambda)$ to a holomorphic function $A_\nu(t,\lambda)$ as ${m\to\infty}$.

Similarly, for each $k\in\N$, the sequence $Y_{\nu,k,m}(t,\lambda)$ converges uniformly in $(t,\lambda)$ to a holomorphic function $Y_{\nu,k}(t,\lambda)$ as $m\to\infty$. 
\end{lem}

\begin{proof}
Choose $\varepsilon,\delta>0$ sufficiently small so that Lemma~\ref{lem:inverse_branch} holds for $|t|<\varepsilon$ and $|\lambda-\lambda_0|<\delta$. In particular,
\begin{equation}
\sup_{z\in B(\alpha_1,r_0)\cup B(\alpha_2,r_0)}|\partial_z\Phi_{n,t,\lambda}(z)| \le C|t|
\label{eq:bounded_derivative}
\end{equation}
for every $n\in\{1,2,3\}$. Shrinking $\varepsilon$ further if needed, we can assume that $q=C\varepsilon<1$.

Fix $k\le m$, comparing two consecutive terms gives
\[
\begin{aligned}
Y_{\nu,k,m+1} &= \Phi_{\nu_k}\circ\cdots\circ\Phi_{\nu_m}\left(\Phi_{\nu_{m+1}}(\alpha_{\nu_{m+2}}) \right),\\
Y_{\nu,k,m} &= \Phi_{\nu_k}\circ\cdots\circ\Phi_{\nu_m}\left(\alpha_{\nu_{m+1}}\right).
\end{aligned}
\]
Since $\Phi_{\nu_{m+1}}(\alpha_{\nu_{m+2}})\in D_{\nu_{m+1},t}$, we have
\[
\left|\Phi_{\nu_{m+1}}(\alpha_{\nu_{m+2}})-\alpha_{\nu_{m+1}}\right| \le \rho|t|.
\]
Applying Equation~\eqref{eq:bounded_derivative} successively to $\Phi_{\nu_m},\ldots,\Phi_{\nu_k}$ gives
\[
|Y_{\nu,k,m+1}-Y_{\nu,k,m}| \le \rho|t|(C|t|)^{m-k+1} \le \rho\varepsilon q^{m-k+1}.
\]

Therefore, for $N>M\ge k$,
\[
|Y_{\nu,k,N}-Y_{\nu,k,M}| \le \sum_{m=M}^{N-1}|Y_{\nu,k,m+1}-Y_{\nu,k,m}| \le \rho\varepsilon\sum_{m=M}^{N-1}q^{m-k+1} \le \frac{\rho\varepsilon}{1-q}\,q^{M-k+1}.
\]
The right-hand side tends to $0$ as $M\to\infty$, uniformly for $|t|<\varepsilon$ and $|\lambda-\lambda_0|<\delta$.

Thus, for each fixed $k$, the sequence $Y_{\nu,k,m}$ converges uniformly to a holomorphic function $Y_{\nu,k}$. Taking $k=0$ gives $A_{\nu,m}\to A_\nu$ uniformly, with $A_\nu$ holomorphic.
\end{proof}

Now we use implicit function theorem to show that $A_{\nu}(t, \lambda) = c_{+,3}(t, \lambda)$ defines a holomorphic function.
\begin{prop}\label{lem:parameter_solution}
    The equation $A_{\nu}(t, \lambda) = c_{+,3}(t, \lambda)$ has a unique holomorphic solution $\lambda_\nu(t)$ in a neighborhood of $t = 0$ with $\lambda_{\nu}(0)=\lambda_0$.
\end{prop}

\begin{proof}
Consider the map
\[
F(t,\lambda):=A_\nu(t,\lambda)-c_{+,3}(t,\lambda).
\]
By Lemma~\ref{lem:converge} and the construction of $c_{+,3}$, $F$ is holomorphic near $(0,\lambda_0)$. 

Since $\Phi_{n,0,\lambda}(z)=\alpha_n$, we have $A_\nu(0,\lambda) = \lim_{m\to\infty}A_{\nu,m}(0,\lambda) = \alpha_{\nu_0}=\alpha_3$. As $c_{+,3}(0,\lambda)=\lambda/2+19\sqrt{2}/2$ and $c_{+,3}(0,\lambda_0)=\alpha_3$, it follows that $F(0,\lambda_0)=0$ and $\partial_\lambda F(0,\lambda_0)=-1/2\ne0$.

By the holomorphic implicit function theorem, there exists a unique holomorphic function $\lambda_\nu$ near $t=0$ satisfying $\lambda_\nu(0)=\lambda_0$ and $F\bigl(t,\lambda_\nu(t)\bigr)=0$.
\end{proof}

\begin{defn}\label{def:3.5}
    For an auxiliary admissible sequence $\nu$ with $\nu_0 = 3$, and $\nu_n \in \{1,2\}$ for $n \geq 1$, we define
    $$
    f_{t, \nu}(z) := f_{t, \lambda_\nu(t)}(z).
    $$
    Let $F_{t,\nu}$ denote a normalized homogeneous lift of $f_{t,\nu}$.
\end{defn}

\begin{proof}[Proof of Theorem~\ref{thm:order}]
We have already computed the itinerary of $c_-$ in Lemma~\ref{lem:c-_itinerary}, since it is independent of the choice of $\lambda$.

We now consider the orbit of $c_+$. $\pi_\mathcal{T}(c_+) = 3$, so its initial transition $M_{3,t}\to M_{4,t}\to M_{5,t}$ gives the itinerary $345$ and, by Equation~\eqref{eq:psi} and Proposition~\ref{lem:parameter_solution}, lands at
\[
f_{t,\nu}^3(c_+) = t\,c_{+,3}(t,\lambda_\nu(t))=tA_\nu(t,\lambda_\nu(t))=tY_0=x_0,
\]
where $Y_k:=Y_{\nu,k}(t,\lambda_\nu(t))$ and $x_k:=tY_k=M_{1,t}(Y_k)$.

Set $m=\nu_k$. Since $Y_k = \Phi_{\nu_k,t,\lambda_\nu(t)}(Y_{k+1})$ by Equation~\eqref{eq:Y}, Lemma~\ref{lem:inverse_branch} and Equation~\eqref{eq:H} give
\[
x_k=M_{1,t}(\alpha_m+tW_{m,\nu_{k+1}}\bigl(t,\lambda_\nu(t),Y_{k+1}\bigr))
, \quad\text{and } f_{t,\nu}^{2m+3}(x_k)=tY_{k+1}=x_{k+1}.
\]

Starting from $x_k = M_{1,t}(\alpha_m + O(t))$, iterating the loop $M_{1,t} \to M_{2,t} \to M_{1,t}$ gives $f_{t,\nu}^{2j}(x_k) = M_{1,t}(\alpha_{m-j} + O(t))$ for $0 \leqslant j \leqslant m$ since $R(\alpha_j) = \alpha_{j-1}$. Because $\alpha_{m-j} \neq 0$ for $0 \leqslant j < m$, the first $m$ loops record $(12)^m$ and arrive at
\[
f_{t,\nu}^{2m}(x_k) = M_{1,t}(\alpha_0 + O(t)) = \sqrt{2}t + O(t^2) = M_{3,t}(O(1)).
\]

The subsequent transition $M_{3,t} \to M_{4,t} \to M_{5,t} \to M_{1,t}$ records $345$ and lands at $f_{t,\nu}^{2m+3}(x_k) = x_{k+1}$. Thus, the orbit segment from $x_k$ to $x_{k+1}$ contributes $(12)^m 345 = (12)^{\nu_k} 345=w_{\nu_k}$, and the itinerary of $c_+$ is
\[
345w_{\nu_0} w_{\nu_1} w_{\nu_2}\cdots=\iota(\nu). \qedhere
\]
\end{proof}

\section{Transcendence of Lyapunov exponent}
\label{sec:final}

In this section, we complete the proof of Theorem~\ref{thm:main}. 
Specifically, we first compute the {\em itinerary of orders} of $c_\pm$ by Theorem~\ref{thm:order} and relate them to $\sigma_{F_{t,\nu}}(f_{t,\nu}^n(c_\pm))$. Then, we show that while $\eta_{F_{t,\nu}}(c_-)$ is rational, we can choose $\nu$ so that $\eta_{F_{t,\nu}}(c_+)$ is transcendental. This completes the proof of the main theorem.

For each $n\in \N$, we define the binary word $b_n:= (10)^n110$. Let $\nu$ be an auxiliary admissible sequence. Then we define the binary sequence
$$
(\epsilon_n(\nu))_n = 110 b_{\nu_0} b_{\nu_1} b_{\nu_2}\cdots.
$$

\begin{prop}
\label{lem:critical_height}
    Let $\nu$ be an auxiliary admissible sequence and let $f_{t,\nu}$ be the family in Definition~\ref{def:3.5}.
    Then for the two critical points $c_+$ and $c_-$, we have
    \begin{itemize}
        \item $\eta_{F_{t,\nu}}(c_+) = \frac12\sum_{n\ge0}\frac{\epsilon_n(\nu)}{2^n}$;
        \item $\eta_{F_{t,\nu}}(c_-) = 2/3$.
    \end{itemize}
    In particular, if $\nu$ is not eventually periodic, then $\eta_{F_{t,\nu}}(c_+)$ is irrational.
    Moreover, there exists $\nu$ so that $\eta_{F_{t,\nu}}(c_+)$ is transcendental.
\end{prop}

\begin{proof}
Let $v=\operatorname{ord}_{t=0}$ be the order of vanishing at $t = 0$. We take the normalized homogeneous lift of $f_{t,\nu}$ to be
\[
F_{t,\nu}(Z,W) = \bigl((W+aZ)(Z-t^2W),\,W(Z+t^2W)\bigr),
\]
where $a = a(t,\lambda_\nu(t))$.

Recall for $F=(P,Q)$ and normalized homogeneous coordinates $X=(X_1,X_2)$, the order function is $\sigma_F(x)=\min\{v(P(X)),v(Q(X))\}$.

In our case, the order function of $F_{t,\nu}$ takes a particularly simple form at points of nonnegative valuation. For $v(x)\ge0$, we can use the normalized homogeneous coordinates $(x,1)$, giving
\[
P(x,1)=(1+ax)(x-t^2), \quad Q(x,1)=x+t^2.
\]
If $v(x)=0$, then $v(Q(x,1))=0$, so $\sigma_{F_{t,\nu}}(x)=0$. If $v(x)>0$, then $v(1+ax)=0$, and hence
\[
\sigma_{F_{t,\nu}}(x)=\min\{v(x-t^2),v(x+t^2)\}=\min\{v(x),2\}.
\]

For this proof, the only relevant cases are $v(x)=0,1,2$, so we have
\begin{equation}
    v(x)=0,1,2 \quad\Longrightarrow\quad \sigma_{F_{t,\nu}}(x)=0,1,2.
\label{eq:sigma}
\end{equation}

Now, we compute the itinerary of orders of the critical points. For $z(t)$ holomorphic near $t=0$, the valuations of $M_{1,t}(z(t)),M_{2,t}(z(t)),\ldots,M_{5,t}(z(t))$ are $1,0,1,0,2$ respectively, assuming $z(0)\ne0$ for $M_{1,t}$.

From Theorem~\ref{thm:order}, we have that the itinerary of $c_+$ is $345w_{\nu_0} w_{\nu_1} w_{\nu_2}\cdots$, so its itinerary of orders is 
\[
102\,(10)^{\nu_0}102\,(10)^{\nu_1}102\,(10)^{\nu_2}102\cdots.
\]

Since $1+\frac0{2}+\frac2{2^2} = 1+\frac1{2}+\frac0{2^2}$, replacing each $102$ with $110$ preserves the weighted sum defining $\eta_{F_{t,\nu}}(c_+)$ and transforms the itinerary of orders of $c_+$ into 
$$
(\epsilon_n(\nu))_{n}=110b_{\nu_0}b_{\nu_1}b_{\nu_2}\cdots,
$$
where $b_n=(10)^n110$. By Equation~\eqref{eq:sigma}, we have
\[
\eta_{F_{t,\nu}}(c_+) = \frac{1}{2}\sum_{n\geq 0}\frac{\sigma_{F_{t,\nu}}(f_{t,\nu}^n(c_+))}{2^n} = \frac12\sum_{n\ge0}\frac{v(f_{t,\nu}^n(c_{+}))}{2^n}
= \frac12\sum_{n\ge0}\frac{\epsilon_n(\nu)}{2^n}.
\]

As shown in Theorem~\ref{thm:order}, $c_-$ has itinerary $1212\cdots$, so its itinerary of orders is $1010\cdots$, and
\[
\eta_{F_{t,\nu}}(c_-) = \frac12\sum_{n\ge0}\frac{v(f_{t,\nu}^n(c_{-}))}{2^n} = \frac12\sum_{j\ge0}\frac1{2^{2j}} = \frac23.
\]

It remains to prove the two consequences. Note that the coding $\nu\longmapsto(\epsilon_n(\nu))_{n}$ is injective, uniquely determined by the position of each $11$. If $\nu$ is not eventually periodic, then it follows from \cite[Proposition 3.2]{DG19} that $\eta_{F_{t,\nu}}(c_+) = \frac12\sum_{n\ge0}\frac{\epsilon_n(\nu)}{2^n}$ is irrational.

Finally, there are uncountably many sequences $\nu=(3,\nu_1,\nu_2,\ldots)$, where each $\nu_j\in\{1,2\}$. Every sequence $(\epsilon_n(\nu))_{n}$ contains infinitely many $0$'s and infinitely many $1$'s, so none is eventually constant, and the ambiguity $0.a_1\cdots a_N1000\cdots = 0.a_1\cdots a_N0111\cdots$ of binary expansions does not occur in this family. 

Therefore, the map
\[
(\epsilon_n(\nu))_{n} \longmapsto \frac12\sum_{n\ge0}\frac{\epsilon_n(\nu)}{2^n}
\]
is injective. It follows that the set of values $\eta_{F_{t,\nu}}(c_+)$ is uncountable. Since the set of algebraic numbers is countable, there exists $\nu$ for which $\eta_{F_{t,\nu}}(c_+)$ is transcendental.
\end{proof}

\begin{proof}[Proof of Theorem~\ref{thm:main}]
By Proposition~\ref{lem:critical_height}, choose a sequence $\nu$ such that $\eta_{F_{t,\nu}}(c_+)$ is transcendental, and consider the corresponding family $f_t=f_{t,\nu}$. Since $\lambda_\nu$ is holomorphic near $0$, this is a holomorphic family of quadratic rational maps on a small punctured disk, with coefficients extending holomorphically across $0$. Writing $F=F_{t,\nu}$, Equation~\eqref{eq:height} gives
\[
L_{\mathrm{NA}}=-\eta_F(c_+)-\eta_F(c_-)+q_F=-\eta_F(c_+)-\frac{2}{3}+q_F, \qquad q_F\in\mathbb Q.
\]
Thus, $L_{\mathrm{NA}}$ is transcendental. Choosing $r>0$ sufficiently small and setting $\widetilde f_s=f_{rs}$ for $s\in\mathbb D^*$ gives us the desired family.
\end{proof}

\end{document}